\documentclass[preprint,3p]{elsarticle}
\usepackage[T1]{fontenc}
\usepackage{amsmath,amssymb,amsthm,newtxtext,newtxmath,microtype,needspace}
\usepackage[hidelinks]{hyperref}
\biboptions{numbers,sort&compress}
\newtheorem{theorem}{Theorem}

\newcommand{\step}[1]{\par\smallskip\noindent\textit{#1.}\enspace}
\makeatletter
\let\ps@pprintTitle\ps@plain
\makeatother
\begin{document}
\begin{frontmatter}
\title{A short proof of Kostochka’s theorem on total coloring of multigraphs of maximum degree five}

\author[affil1]{Rongjin Su}
\ead{rongjinsu@outlook.com}

\author[affil1]{Enqiang Zhu\corref{cor1}}
\ead{zhuenqiang@gzhu.edu.cn}
\cortext[cor1]{Corresponding author}

\affiliation[affil1]{organization={Institute of Computing Science and Technology, Guangzhou University}, city={Guangzhou}, postcode={510555},  country={China}}

\begin{abstract}
We give a short proof of Kostochka's theorem that every loopless multigraph of maximum degree at most five admits a total seven-coloring.
\end{abstract}
\end{frontmatter}

\section{Introduction}

Multigraphs are finite and loopless. Vertex degrees count edge multiplicities, whereas
neighborhoods consist of distinct vertices. A \emph{proper total coloring} of a multigraph $G$
assigns colors to its vertices and edges so that
adjacent vertices, adjacent edges, and incident
vertex--edge pairs receive distinct colors. All vertex, edge, and total
colorings are assumed to be proper.
A \emph{total $k$-coloring} of $G$ is a total
coloring of $G$ using at most $k$ colors.

Our aim is to give a short proof of Kostochka's
theorem~\cite{K} that every multigraph of maximum degree at
most five admits a total coloring with seven
colors.  Our approach is motivated by the following
observation. In a total coloring, the edges
of each color form a matching, and a vertex can
receive that color only if it is left unmatched by
the corresponding matching. Conversely, if a matching
is maximal in $G$, then the vertices it leaves
unmatched form an independent set. Thus the edges
of a maximal matching and all vertices it leaves
unmatched can be assigned the same color.
This observation leads us to seek an admissible
family of maximal matchings.

Let $G$ be a multigraph and let
$\mathcal{M}=(M_1,\ldots,M_p)$ be a family of
pairwise edge-disjoint matchings in $G$.
For each $i\in\{1,\ldots,p\}$, let $D(M_i)$ denote
the set of vertices of $G$ left unmatched by $M_i$.
We call $\mathcal{M}$ \emph{admissible} if each
vertex of $G$ is left unmatched by at most one of
the matchings $M_1,\ldots,M_p$, or equivalently,
if the sets $D(M_1),\ldots,D(M_p)$ are pairwise
disjoint. The \emph{total size} of $\mathcal{M}$ is defined
as \( \sum_{i=1}^{p}|M_i|\). 
For a fixed positive integer $p$, we call an
admissible family $\mathcal{M}$ \emph{optimal} if
its total size is maximum among all admissible
families of $p$ matchings in $G$. 
Although a maximum
matching is necessarily maximal, an optimal admissible
family need not consist of maximal matchings, since
an edge joining two vertices left unmatched by one
matching may already belong to another. Our first theorem shows that, for three matchings
in a five-regular multigraph, requiring each matching
to be maximal does not reduce the maximum total size
of an admissible family.

\begin{theorem}\label{pack}
Every five-regular multigraph admits an optimal
admissible family of three matchings, each of which
is maximal in the original multigraph.
\end{theorem}

Theorem~\ref{pack} allows us to assign three distinct
colors to the three matchings and to extend each
color to all vertices left unmatched by the
corresponding matching. Starting from this partial total coloring, we use
local color transfers and four additional colors
to complete the total coloring, thereby obtaining
a short proof of the following theorem.

\begin{theorem}[Kostochka~\cite{K}]\label{total}
Every multigraph of maximum degree at most five
admits a total $7$-coloring.
\end{theorem}

It suffices to prove Theorem~\ref{total} for
five-regular multigraphs. Let $G$ be a multigraph
of maximum degree at most five. Take two disjoint
copies of $G$ and join the two copies of each
vertex of degree less than five by an edge.
Repeating this construction at most five times
yields a five-regular multigraph containing $G$
as a subgraph. Any proper total coloring of the
resulting multigraph restricts to a proper total
coloring of $G$. Our proof requires neither the
existence of a perfect matching in the five-regular
multigraph nor a reduction along small edge cuts.

\section{Maximum matchings and independent transversals}
\step{The structure of maximum matchings}
For a loopless multigraph $J$, let $\nu(J)$ denote its
matching number and $o(J)$ the number of components of
odd order in $J$. Let $J^\ast$ be the underlying simple graph obtained
from $J$ by retaining exactly one edge between each
pair of adjacent vertices. Every matching of $J$ yields a matching of the same
size in $J^\ast$, and every matching of $J^\ast$ is
also a matching of $J$. Hence $\nu(J)=\nu(J^\ast)$. For every
$S\subseteq V(J)$, the graphs $J-S$ and $J^\ast-S$
have the same components in terms of their vertex sets,
and hence $o(J-S)=o(J^\ast-S)$. Applying the
Tutte--Berge formula~\cite{Berge} to $J^\ast$, we obtain
\[
\begin{aligned}
    |V(J)|-2\nu(J)= |V(J^\ast)|-2\nu(J^\ast)= \max_{S\subseteq V(J^\ast)}
       \bigl(o(J^\ast-S)-|S|\bigr)= \max_{S\subseteq V(J)}
       \bigl(o(J-S)-|S|\bigr).
\end{aligned}
\]
Thus the Tutte--Berge formula holds for loopless
multigraphs as well, with the left-hand side counting
the vertices left unmatched by a maximum matching
of $J$. 

Among all sets $S\subseteq V(J)$ maximizing
$o(J-S)-|S|$, we choose one of largest cardinality. We claim that any
component $C$ of $J-S$ is of odd order and factor-critical. If $|V(C)|$ is even, then
for any $u\in V(C)$, the graph $C-u$ has at least
one component of odd order. The set $S\cup\{u\}$ is contrary to the choice of $S$ by \[o(J-(S\cup\{u\}))-|S\cup\{u\}|\ge o(J-S)-|S|.\] Thus $|V(C)|$ is odd.
Suppose that $C-y$ has no
perfect matching for some $y\in V(C)$. Since $C-y$
has even order, the formula above gives a set
$Z\subseteq V(C-y)$ such that 
\[
    o(C-y-Z)-|Z|
    = |V(C-y)|-2\nu(C-y)\ge 2.
\]
Let $S'=S\cup Z\cup\{y\}$. Then
\[
\begin{aligned}
    o(J-S')-|S'|= o(J-S)-1+o(C-y-Z)-|S|-|Z|-1\ge o(J-S)-|S|,
\end{aligned}
\]
again contradicting the choice of $S$. This proves
the claim.

Let $\mathcal{C}$ be the set of components of $J-S$,
and let $B$ be the bipartite graph with bipartition
$(S,\mathcal{C})$ in which $x\in S$ is adjacent to
$C\in\mathcal{C}$ if and only if $x$ has a neighbor
in $C$ in $J$. Let $M$ be a maximum matching of $J$, and let $t$
be the number of components of $J-S$ joined to $S$
by edges of $M$. Clearly, $t\le |S|$. Since every
component of $J-S$ has odd order, each of the
$|\mathcal{C}|-t$ components not joined to $S$ by
an edge of $M$ contains at least one vertex left
unmatched by $M$. Hence, by the Tutte--Berge formula
and the choice of $S$,
\[
    |\mathcal{C}|-|S|
    = |V(J)|-2|M|
    \ge |\mathcal{C}|-t
    \ge |\mathcal{C}|-|S|.
\]
Thus equality holds throughout. In particular,
$M$ matches the vertices of $S$ to distinct
components of $J-S$ and leaves exactly one vertex
unmatched in each remaining component. 
$B$ has a matching saturating $S$.

Conversely, every matching of $B$ saturating $S$
gives rise to a maximum matching of $J$.
For each matched pair $xC$, choose an edge of $J$
joining $x$ to a vertex $v_C\in V(C)$. For each
unmatched component $C$, choose an arbitrary vertex
$v_C\in V(C)$ to be left unmatched. By factor-criticality,
each $C-v_C$ has a perfect matching. Together with
the chosen edges incident with $S$, these perfect
matchings form a maximum matching of $J$.
In particular, the unmatched vertex in each
unmatched component can be prescribed arbitrarily.

By Berge's augmenting path theorem~\cite{Aug},
any matching of $B$ that does not saturate $S$
admits an augmenting path. Since augmentation
preserves all previously matched vertices, repeated
augmentation yields a matching saturating $S$
while keeping every previously matched component
matched.

\step{A weighted criterion for independent transversals}
Let $B$ be a simple graph and let
$\mathcal{P}=\{V_1,\ldots,V_p\}$ be a partition of
$V(B)$. An \emph{independent transversal} of
$\mathcal{P}$ in $B$ is an independent set $T$ in
$B$ such that $|T\cap V_i|=1$ for every
$i\in\{1,\ldots,p\}$.

We use the following sufficient condition for the
existence of an independent transversal. Let
$\rho\colon V(B)\to\mathbb{R}_{\ge0}$ be a weight
function, and for each $X\subseteq V(B)$, let
\(    \rho(X)=\sum_{x\in X}\rho(x)\).
Suppose that the following two conditions hold:
\begin{enumerate}
    \item $\rho(V_i)\ge1$ for every
    $i\in\{1,\ldots,p\}$.
    \item Every nonempty subgraph $B'$ of $B$
    without isolated vertices contains an edge
    $uv$ such that
    \( \rho(N_{B'}[u]\cup N_{B'}[v])\le1.
    \)
\end{enumerate}
Then $B$ admits an independent transversal of
$\mathcal{P}$.

For completeness, we give a proof using the
topological Hall theorem and Meshulam's inequality.
For a graph $H$, the family of all independent sets
of $H$ forms a simplicial complex, called the
\emph{independence complex} of $H$.
Following~\cite{HW}, let $\eta(H)$ denote the
topological connectivity of this complex plus two.

For each $I\subseteq\{1,\ldots,p\}$, let
\(    B_I=B\left[\bigcup_{i\in I}V_i\right].\)
By the topological Hall theorem
\cite[Theorem~7]{HW}, $B$ admits an independent
transversal of $\mathcal{P}$ if
\( \eta(B_I)\ge |I|\) for every \(I\subseteq\{1,\ldots,p\}\).
To verify this condition, we use Meshulam's
inequality~\cite[Theorem~13]{HW}, which states
that for every graph $H$ and every edge
$uv\in E(H)$,
\[
    \eta(H)\ge
    \min\bigl\{\eta(H-uv),\,
    1+\eta(H-(N_H[u]\cup N_H[v]))\bigr\}.
\]
Here $H-uv$ is obtained from $H$ by deleting the
edge $uv$, whereas $H-(N_H[u]\cup N_H[v])$ is
obtained by deleting $u$, $v$, and all their
neighbors. 

We claim that
\(
    \eta(B')\ge\rho(V(B'))
\)
for every subgraph $B'$ of $B$.
We proceed by induction on $|E(B')|$.
The claim holds when $B'$ is empty, since
$\eta(\varnothing)=0$. It also holds whenever
$B'$ has an isolated vertex, since in this case
$\eta(B')=\infty$ by~\cite[Lemma~12(a),(b)]{HW}.
Suppose now that $B'$ is nonempty and has no
isolated vertices. By condition~(2), there exists
an edge $uv\in E(B')$ such that, with
\(
    X=N_{B'}[u]\cup N_{B'}[v],
\)
we have $\rho(X)\le1$. Both $B'-uv$ and $B'-X$
are subgraphs of $B$ with fewer edges than $B'$.
The induction hypothesis therefore gives
\(
    \eta(B'-uv)\ge\rho(V(B'))
\)
and
\[
\begin{aligned}
    \eta(B'-X)\ge \rho(V(B')\setminus X)= \rho(V(B'))-\rho(X)\ge \rho(V(B'))-1.
\end{aligned}
\]
Applying Meshulam's inequality, we obtain
\[
\begin{aligned}
    \eta(B')\ge \min\bigl\{\eta(B'-uv),\,                    1+\eta(B'-X)\bigr\}\ge \rho(V(B')),
\end{aligned}
\]
which proves the claim.

Finally, for every $I\subseteq\{1,\ldots,p\}$,
the claim and condition~(1) yield
\[
\begin{aligned}
    \eta(B_I)\ge \rho(V(B_I))= \sum_{i\in I}\rho(V_i)\ge |I|.
\end{aligned}
\]
The existence of an independent transversal of
$\mathcal{P}$ now follows from the topological
Hall theorem.

\section{Three maximal matchings}

\begin{proof}[Proof of Theorem~\ref{pack}]
Let $G$ be five-regular. Regard the matchings $M_i$ as colors, let $D_i$ be the set of vertices unmatched by $M_i$, and call edges in no matching unused.

\step{An alternating path observation}
In an optimal family, no unused edge lies inside a $D_i$. If an unused edge joins $x\in D_i$ to $z\in D_j$ with $i\ne j$, then $x,z$ are the ends of the same path in $M_i\cup M_j$. Otherwise switching on the path at $x$ would allow the edge to be added to $M_j$. The switch preserves the number of matchings covering each vertex. In particular, $x$ has at most one distinct unused neighbor in $D_j$.

\step{Existence}
A single matching is admissible. Given an admissible family of size $j=1$ or $2$, choose an optimal one of that size. Let $U=\bigcup_{i=1}^j D_i$ and let $L$ be the spanning graph of unused edges. Its maximum degree is at most $6-j$, with equality at every vertex of $U$. The underlying simple graph of $L[U]$ has maximum degree at most one by the observation. In the above decomposition of $L$, every component contained in $U$ is therefore a singleton. Each sends $6-j$ edges to $S$, and each vertex of $S$ receives at most $6-j$. Counting edges for any subfamily gives Hall's condition~\cite{Hall}. Pair all these singletons, augment to saturate $S$, and leave a vertex outside $U$ unmatched in every unpaired component. The resulting matching covers $U$ and extends the family. This proves existence for $j=3$.

\step{Replacing one matching}
Fix an optimal triple. We make $M_3$ maximal while preserving the maximality of any member already maximal. Let
\[
 W=D_1\cup D_2,\qquad J=G-(M_1\cup M_2).
\]
Vertices of $W$ have degree four in $J$ and the others degree three. The matching $M_3$ covers $W$ and is maximum in $J$, since augmentation would preserve coverage of $W$. Call any maximum matching of $J$ covering $W$ a \emph{replacement}. The underlying simple graph of $J[W]$ is bipartite, being the union of two matchings, one from the unused edges by the observation and one from $M_3$.

Choose $S$ for $J$ as above. For each component $C$ of $J-S$, let
\[
 O_C=V(C)\setminus W,\qquad \ell_C=|O_C|,\qquad e_C=|E_J(C,S)|.
\]
Here $E_J(C,S)$ contains all edges between $C$ and $S$. The sum $\ell_C+e_C$ is even by the degree sum. If $\ell_C=0$, factor-criticality and bipartiteness force $C$ to be a singleton, giving $e_C=4$.

\step{Choices}
Form a part for each $C$. For every edge from $C$ to $S$, include a separate token representing that edge. Also include each vertex of $O_C$ as an ordinary candidate. A token pairs $C$ with a vertex of $S$, while a candidate specifies a vertex that may be left unmatched if $C$ is unpaired. For an ordinary candidate $x$ let $t(x)=|N_J(x)\cap W|$.
If a replacement leaves $x$ unmatched, these neighbors are joined to $x$ by unused edges, and belong to distinct $D_i$ by the observation. Moreover, if $z\in N_J(x)\cap D_i$, no replacement can leave both $x$ and its $M_i$-neighbor unmatched. The path in colors $i,3$ would then consist of that single $M_i$-edge, yet would have to end at $z\in D_i$.

Give all tokens weight $1/4$. If $\ell_C+e_C\ge4$, give each candidate weight $1/4$. The only remaining possibility is $\ell_C+e_C=2$. A nonsingleton factor-critical component has at least two distinct neighbors at every vertex, since deleting a sole neighbor would isolate that vertex. The component here is not a singleton by the degree formula. If $\ell_C=1$, the sole candidate has $t(x)\ge2$. If $\ell_C=2$, both candidates have $t(x)\ge1$. In these parts, if some candidate has $t(x)\ge2$, give one such candidate weight one and all other candidates in the part weight zero.

We are left with $\ell_C=2$, $e_C=0$ and $t(x)=1$ at both candidates. For either candidate $x$, let $z$ be its unique $J$-neighbor in $W$, say $z\in D_i$, and let $\{i,j\}=\{1,2\}$. If for some such $x$ its $M_j$-neighbor is an ordinary candidate with $t=0$, fix one such $x$ and add $z$ as a third candidate, with \emph{base} $x$. Give the three candidates weight $1/3$ each. Otherwise give the two candidates weight $1/2$ each. Every ordinary candidate is its own base.

\step{Conflicts}
Join tokens precisely when they use the same vertex of $S$. There are no token--candidate edges. Join candidates from different parts if they are adjacent in $G$ and some replacement leaves both bases unmatched. Such an adjacency lies in $M_1\cup M_2$. An added candidate has degree at most one in this conflict graph, as it misses color $i$.

For ordinary candidates the color exclusion proved above still holds against added candidates. To see this, suppose an ordinary candidate $a$ conflicts with an added $z\in D_i$ of base $x$. Their edge has color $j$. Take a witnessing replacement. The unused edge $xz$ makes $x,z$ the ends of a path in colors $3,i$. Switch on it. Now $a,z$ both miss color $3$, and $M_j,D_j$ and all unused edges are unchanged. An original $J$-edge from $a$ to $D_j$ would be unused and force the path in colors $3,j$ from $a$ to end in $D_j$, although it consists of $az$ alone. This is impossible.

Thus ordinary candidates with $t\ge2$ are isolated, including any that no replacement can leave unmatched. Those with $t=1$ have degree at most one and the others at most two. Every part has weight at least one. To check the transversal criterion in a nonempty subgraph without isolated vertices, use a token edge if present, since its entire clique has at most four tokens. A candidate of weight $1/2$ has degree one in this subgraph. Its neighbor also has degree at most one, since a neighbor of degree two would be an ordinary candidate with $t=0$ joined by the other color $j$, triggering the addition of a third candidate. Its incident edge removes weight at most one. In the absence of such candidates, all weights are at most $1/3$. An edge at a vertex of degree one removes at most three vertices. Otherwise all degrees are two, all weights are $1/4$, and any edge removes at most four vertices.

\step{Realizing the transversal}
Take an independent transversal. The tokens chosen give an incidence matching. Augment it to saturate $S$. In each component still unpaired leave the base of its chosen candidate unmatched. All bases are outside $W$, so this gives a replacement. For each unpaired part represented by an added $z\in D_i$ with base $x$, switch colors $3,i$ on the path between $x$ and $z$. These switches may be performed successively. The endpoint pairs are disjoint, and at each stage the family remains optimal and the edge $xz$ remains unused. Only the two endpoints change their missing colors, so all pairs awaiting a switch retain their missing colors. The alternating path observation applies anew at every step.

The final $D_3$ consists of the chosen candidates in the unpaired parts. The replacement before the switches witnesses any conflict between them, so $D_3$ is independent. For $i=1,2$, each vertex $x$ entering $D_i$ has no neighbor in the retained part of $D_i$. Its only $J$-neighbor in $W$ has left, its original $M_i$-neighbor was covered by $M_i$, and its original $M_j$-neighbor was outside $W$ with $t=0$. Two vertices entering the same $D_i$ lie in different components and cannot be joined by an original $M_j$-edge since both have $t=1$. An original $M_i$-edge between them is excluded by the replacement leaving both bases unmatched. This preserves the independence of each previously independent $D_i$. Treating the three matchings in turn proves the theorem.
\end{proof}

\step{Shortcut for simple graphs}
In this case $\ell_C+e_C\ge4$ always. For $|C|=1,3$ this follows from $\ell_C+e_C=4|C|-2|E(C)|$. Otherwise, if $\ell_C+e_C\le2$, then $w=|C|-\ell_C\ge3$. Each vertex in $C\cap W$ has at most two neighbors in $W$, giving $2w\le3\ell_C+e_C\le6$. Equality requires $w=3$ and each of those three vertices to have two neighbors among the three, contradicting bipartiteness. Thus uniform weights $1/4$ suffice, with no additional candidates or switches.

\section{Four more colors}

\begin{proof}[Proof of Theorem~\ref{total}]
Let $G$ be five-regular. Any $K_6$ is a component and may be colored separately. Give its vertices distinct indices in $\mathbb Z_7$, coloring vertex $i$ by $2i$ and edge $ij$ by $i+j$. These colors are proper by cancellation modulo seven. Assume now that the underlying simple graph contains no $K_6$.

Give the matchings of Theorem~\ref{pack} distinct special colors and give each vertex in $D_i$ color $i$. This is proper, since each $D_i$ is independent and the three sets are disjoint. Let $W$ now be their union and $H$ the spanning multigraph of unused edges. Its degrees are three on $W$ and two elsewhere.

\step{An independent deletion set}
In the underlying simple graph choose a smallest $X$ outside $W$ such that $A=V(G)\setminus(W\cup X)$ induces a four-colorable graph. Subject to this minimize the number of edges inside $X$. Every $x\in X$ sees all four colors in every four-coloring of $A$, since otherwise the coloring would extend to $x$. Thus $x$ has at most one edge to $X\cup W$, counting multiplicity.

We show that a minimizer can be chosen independent. If $x$ has a neighbor in $X$, consider the simple graph $J$ induced by $A\cup\{x\}$. It is not four-colorable. Call $v$ movable if $J-v$ is four-colorable. For any movable $v$, replacing $x$ by $v$ in $X$ shows by the second minimum that $v$ has a neighbor in $X\setminus\{x\}$. Thus $d_J(v)\le4$, and equality holds because all four colors must occur on its neighbors in $J-v$. In a four-coloring of $J-v$ the four neighbors thus have distinct colors. Uncoloring any one of them and giving its color to $v$ makes that neighbor movable. Starting at $x$, the whole component is four-regular, and it is not four-colorable since $J-x$ is. By Brooks' theorem~\cite{Brooks} it is a $K_5$, say $C$.

No $y\in X\setminus\{x\}$ has two neighbors in $C$. Otherwise it has at most three neighbors in $A\setminus C$. Choose a color absent on them and a nonneighbor $z$ of $y$ in $C$, possible since there is no $K_6$. Delete just one vertex of $C-\{z\}$ in place of $x,y$, color the remaining clique with the chosen color at $z$, and give $y$ that color too. This contradicts the first minimum.

Whenever an edge of $X$ remains, choose an unfixed endpoint $x$, exchange it with any vertex of $C-x$, and permanently fix the incoming vertex. Both minima are preserved. Each exchange replaces only the component $C-x$ of $G[A]$ by another $K_4$ on the same five vertices. No later unfixed endpoint can use this new component, since it was in $X$ at the earlier exchange and had at most one neighbor in that $K_5$. Thus the fixed vertices come from distinct original components of $G[A]$ and are pairwise nonadjacent. This justifies the choice of an unfixed endpoint at every step, and the process ends since the number of unfixed vertices decreases.

\step{Choosing the transfers}
Color $A$ properly with four ordinary colors from a set $S$ disjoint from the special colors. For each ordinary color and each $U\subseteq X$, there are at least $|U|$ neighbors of $U$ in $A$ of that color. Otherwise deleting those neighbors instead of $U$ allows all of $U$ to receive that color, contradicting minimality. Hall's theorem gives each $x$ four representatives in $A$, one per color, with all representatives globally distinct.

If $x$ has a neighbor in $W$, discard any representative joined to $x$ by a matching edge of that neighbor's special color. At most one is discarded. With $U$ the vertices still unordered, at least $3|U|$ representatives remain for them, and at most $2|U|$ have an $H$-neighbor in $U$. Choose a representative $y$ with no such neighbor, append its vertex $x$ to the order and remove $x$ from $U$. Repeat until the order is complete. Each chosen $xy$ lies outside $H$. If there are parallel edges choose one of them. Transfer its special color to $x$ and erase it from that edge. The special colors remain proper by independence of $X$ and the discard rule.

\step{Reducing to paths}
Let $W_1$ consist of vertices of $W$ with all their $H$-neighbors in $X$. Choose an inclusion-minimal family $R_0$ of edges of $H-X$ covering $W\setminus W_1$. Each such edge has an endpoint in $W\setminus W_1$ covered only by that edge. Thus the nontrivial components are stars with leaves in $W$. For each $w\in W_1$ let $R_1$ contain the edge to its first $H$-neighbor in the order on $X$. Each $x$ has at most one edge to $W$, so there is no tie even with parallel edges. The graph $F=H-(R_0\cup R_1)$ has maximum degree at most two.

At a vertex of degree two in $F$ one ordinary color is forbidden, namely the vertex color in $A$, the color of its removed edge in $W$, or the eventual color of its selected edge $xy$ at $x\in X$. At a path endpoint the two forbidden colors form its \emph{record}. They come from the vertex and one removed edge in $A$, two removed edges in $W$, or the selected edge and one removed edge in $X$. When coloring an edge creates a new endpoint, its record consists of its forbidden color and the color just used. A restriction or record is known when all its defining colors have been assigned.

For each nontrivial path component of uncolored $F$-edges of length $d$ with both records $P,Q$ known, maintain
\[
                    Q\ne\sigma^d(P),\qquad \sigma(P)=S\setminus P .
\]
Only star centers can give initial records outside $X$. An $A$-center with one removed edge allows three records, and a $W$-center with two allows all six. Each contributes to only one path, and fixing one record excludes only one at the other end. Color $R_0$ accordingly, giving each star distinct colors avoiding any ordinary center color. Its leaves have no ordinary vertex color.

\step{Local extension}
On a path component of uncolored edges, any edge with known endpoint restrictions can be colored while preserving the invariant, even if a distant record is unknown. If $i$ edges precede it, the left side excludes $P$ for $i=0$. For $i>0$ it excludes the local forbidden color $a$ and excludes $c\ne a$ only if $P$ is known and $\{a,c\}=\sigma^i(P)$. Thus the left side excludes at most two colors, with equality only for the pair $\sigma^i(P)$ when $P$ is known. The same holds on the right with $j$ edges following. Failure requires two complementary pairs, giving $\sigma^j(Q)=\sigma^{i+1}(P)$, contrary to the invariant since $d=i+j+1$.

On an untouched even cycle start with any edge having known restrictions at both ends. Its color belongs to both new records and the remaining length is odd. This includes a cycle of two parallel edges. On an untouched odd cycle, given three consecutive vertices with known restrictions, start on an edge between two of them with different forbidden colors if possible. The new records differ and the remaining length is even. If all three forbid the same color, color the two consecutive edges distinctly avoiding it. The new records intersect and the remaining length is odd.

\step{Finishing in order}
Process the selected edges $xy$ in the prescribed order. All $H$-neighbors of $y$ have known restrictions. Those in $X$ have already been processed, and none lies in $W_1$ since $y\in A$. Complete the $F$-edges at $y$ by the local rule, starting an untouched cycle at the three vertices around $y$ if necessary. The vertex $y$ and its two $H$-edges use at most three ordinary colors. Give $xy$ a remaining color $c$. No other selected edge meets $y$. Both $H$-edges at $x$ are uncolored. Neither belongs to $R_0$, any incident $R_1$-edge is due at this step, and the unknown restriction at $x$ precluded coloring its $F$-edges.

If $x$ has no edge in $R_1$, this fixes its forbidden color without creating a record. Otherwise color its edge $xw\in R_1$ with a color other than $c$. At most one of the three choices violates the invariant at the new record of $x$. At $w$ both other edges lead to later vertices of $X$ and are still uncolored, so only a forbidden color is created. This proves inductively that each step is legal. With all restrictions known, the local rule finishes the remaining paths and cycles. The resulting total coloring is proper.
\end{proof}

\end{document}